\documentclass[11pt,a4paper]{article}
\usepackage{amsfonts,amsmath,amssymb,amsthm,mathrsfs,bm}
\usepackage{graphicx,float,xcolor,booktabs,array}
\usepackage{geometry}
\usepackage{tikz}
\usetikzlibrary{arrows.meta,decorations.pathreplacing,decorations.markings,calc}
\usepackage[colorlinks=true,linkcolor=red,citecolor=blue,urlcolor=blue]{hyperref}
\numberwithin{equation}{section}
\newtheorem{thm}{Theorem}
\newtheorem{lemma}[thm]{Lemma}
\newtheorem{cor}[thm]{Corollary}

\theoremstyle{remark}
\newtheorem{rem}[thm]{Remark}
\def\R{{\mathbb R}}
\def\we{{\mathbf w}}
\def\www{{\widehat{\mathbf w}}}
\def\ooo{{\tilde{\omega}}}

\def\d{\partial}
\def\II{{\mathcal I}}

\def\bw{\overline{\mathbf w}}
\DeclareMathOperator{\re}{Re}
\DeclareMathOperator{\ima}{Im}
\DeclareMathOperator{\supp}{supp}
\def\div{\operatorname{div}}

\begin{document}

\title{Sharpness of the basic velocity estimate through vorticity\\ for the plane steady Navier--Stokes equations}
\author{Mikhail Korobkov\footnotemark[2]  \and Zhixiang Zhuang\footnotemark[3]}
\renewcommand{\thefootnote}{\fnsymbol{footnote}}
\footnotetext[2]{
School of Mathematical Sciences, Fudan University, Shanghai 200433, P.R.China. \newline email: korob@math.nsc.ru}
\footnotetext[3]{School of Mathematical Sciences, Fudan University, Shanghai 200433, P.R.China. \newline email: zxzhuang25@m.fudan.edu.cn}
\date{ }

\date{}
\maketitle

\begin{abstract}
The absence of Sobolev embedding theorems for functions of two variables with a finite Dirichlet integral in an exterior planar domain has been one of the sources of difficulty in the analysis of two-dimensional stationary Navier–Stokes equations. Only recently has this difficulty been successfully overcome: it was discovered that the difference between the mean values of the velocity over two concentric circles can be effectively controlled by the Dirichlet integral within the corresponding annulus through so called ``basic estimates''. The most recent of them, obtained in \cite{KZ26}, says that for solutions defined in the whole disk
\[
|\bw(r_2)-\bw(r_1)|\le C\sqrt{\ln\Bigl(2+\frac{D}{D_\omega}\Bigr)D_\omega},
\]
where $D$ is the Dirichlet integral of the velocity and $D_\omega$ is the $L^2$-norm squared of the vorticity (in the corresponding annulus). We prove that this estimate is sharp: the logarithmic factor cannot be replaced by any function of $D/D_\omega$ that grows more slowly than the logarithm. The counterexample is a family of exact solutions in the unit disk. Each consists of a huge irrotational  flow (={\it strain}\,) $\alpha\nabla^\perp\re z^3$, carrying vorticity that is spread evenly over logarithmically many scales. The main tool is the existence theorem of \cite{KZ26}, whose a priori bound does not depend on the size $\alpha$ of the strain, implying that a large strain freezes the vorticity on its own level lines. 
Before that, a~historical survey of the question is given in the Introduction, starting from the classical elegant Gilbarg--Weinberger's pressure estimates until the recent advances.
\end{abstract}

\ 

{\it Dedicated to Professor Sergey Vodopyanov on the occasion of his jubilee, as a token of deep respect and sincere gratitude for the inspiration that the first of the co-authors drew from his interactions with the honoree—who so generously shared beautiful ideas in the field of geometric analysis.}

\tableofcontents

\section{Introduction: the basic estimates for circle means}\label{s:intro}

We consider the stationary Navier--Stokes system
\begin{equation}\tag{NS}\label{NS}
-\Delta\we+(\we\cdot\nabla)\we+\nabla p=0,\qquad \div\we=0
\end{equation}
in a plane domain $\Omega\subset\R^2$. Here $\we=(u,v)$ is the velocity and $p$ is the pressure. We are interested in solutions with finite Dirichlet integral (= the $D$-{\it solutions}). Throughout,
\[
B_r=\{z\in\R^2:|z|<r\},\qquad S_r=\{|z|=r\},\qquad \Omega_{r_1,r_2}=\{r_1<|z|<r_2\},\qquad
\overline{f}(r)=\frac1{2\pi r}\int_{S_r}f\,ds ,
\]
with the convention $\overline f(0)=f(0)$. The quantities
\begin{equation}\label{D-def}
D=D(r_1,r_2)=\int_{\Omega_{r_1,r_2}}|\nabla\we|^2,\qquad D_\omega=D_\omega(r_1,r_2)=\int_{\Omega_{r_1,r_2}}|\omega|^2,\qquad \omega=\d_y u-\d_x v ,
\end{equation}
are the Dirichlet integral and the vorticity energy. The sign convention for $\omega$ is that of \cite{GW78, MR4595642, KZ26}.

Since the pioneering work of Leray \cite{Leray33}, the main difficulty of the plane exterior problem has been the following. A finite Dirichlet integral does not even imply that the velocity is bounded, let alone that it has a limit at infinity. This is the source of the famous open problems on the plane flow past an obstacle; see \cite{Yudovich03, MR4595642}. The theory developed since then, from Gilbarg--Weinberger \cite{GW74, GW78} and Amick \cite{MR962096} to \cite{MR3974643, MR4093717, MR4178923, MR4264950, MR4360364, MR4538707, MR4903795, KZ26}, rests on a few estimates for the increments $\bw(r_2)-\bw(r_1)$ of the circle means. We call them the \emph{basic estimates}. Sections~\ref{ss:difficulty}--\ref{ss:vort} survey them, and Table~\ref{tab:landscape} summarizes them. Section~\ref{ss:main} states the main new result: the most recent estimate, the one through vorticity, is sharp. Section~\ref{ss:tool} describes the tool behind the proof.

\subsection{The difficulty: the logarithm of the conformal capacity}\label{ss:difficulty}

In three dimensions, the embedding $\dot H^1(\R^3)\hookrightarrow L^6(\R^3)$ gives for a~D-solution an~``$L^6$-limit'' at infinity for free. In the plane, the critical embedding fails. The only general information is the following elementary inequality (see, e.g., \cite[(3.2)]{MR4595642} or \cite[Lemma~10]{KZ26}).

\begin{lemma}\label{l:elem}
For every $f\in W^{1,2}(\Omega_{r_1,r_2})$ with $0<r_1<r_2$,
\begin{equation}\label{e:elem}
|\overline f(r_2)-\overline f(r_1)|\le\Bigl(\frac{1}{2\pi}\ln\frac{r_2}{r_1}\Bigr)^{\frac12}\Bigl(\int_{\Omega_{r_1,r_2}}|\nabla f|^2\Bigr)^{\frac12}.
\end{equation}
\end{lemma}

The proof is a single Cauchy--Schwarz inequality for $\int_{r_1}^{r_2}\overline f\,'(r)\,dr$ with the weight $r$. The inequality is sharp: equality holds for $f=\ln|z|$. The constant $2\pi/\ln(r_2/r_1)$ is exactly the conformal capacity of the ring $\Omega_{r_1,r_2}$. Thus the logarithm in \eqref{e:elem} is the geometric price of the borderline embedding, and it is not a defect of the proof. For example, the function $f=(\ln(2+|z|))^{\frac13}$ has finite Dirichlet integral in $\R^2$, but $\overline f(r)\to\infty$.

It is worth stressing where the difficulty sits. On suitable ``good circles'' the oscillation of $f$ is controlled by $\sqrt D$ without any logarithm: for every $\beta\in(0,1)$ there is a circle $S_r$, $r\in[\beta R,R]$, on which $\sup_{S_r}|f-\overline f(r)|\le C_\beta(\int_{\Omega_{\beta R,R}}|\nabla f|^2)^{\frac12}$ (see \cite[Lemma~6]{MR4595642}, \cite[Lemma~12]{MR4903795}). Hence the whole problem reduces to the \emph{drift of the circle means}. A natural guiding question is: \emph{how much of the logarithm in \eqref{e:elem} can the structure of the Navier--Stokes system remove?}

\subsection{The first miracle: the pressure}\label{ss:pressure}

For the pressure, the answer was found by Gilbarg and Weinberger. It was so interesting and unexpected that it could be considered a kind of small miracle.

\begin{lemma}[Gilbarg--Weinberger {\cite{GW78}}; see {\cite[Lemma~7]{MR4595642}}]\label{l:GW}
Let $(\we,p)$ be a D-solution of \eqref{NS} in $\Omega_{r_1,r_2}$. Then
\begin{equation}\label{e:GW}
|\overline p(r_2)-\overline p(r_1)|\le\frac{1}{2\pi}\int_{\Omega_{r_1,r_2}}|\nabla\we|^2 .
\end{equation}
\end{lemma}

There is no logarithm at all, and no smallness of $D$ is needed. This is remarkable, because $p$ is only ``as regular as $|\we|^2$''. The proof uses the $e_r$-component of \eqref{NS}. In it, the convective term averaged over circles is estimated by the average of  $|\we-\bar\we|\cdot|\nabla\we|$ (see \cite[(2.9)]{MR4595642}), which is controlled by the Dirichlet integral alone. Together with the div--curl structure $\Delta p=2\det\begin{pmatrix}\nabla u\\ \nabla v\end{pmatrix}$, this gives a uniform limit of the pressure at infinity for every D-solution in an exterior domain \cite{GW78}; see \cite[Proposition~9]{MR4595642}. The analogous statement for the velocity turned out to be much harder. It was found only about 45 years later.

\subsection{The first basic estimate for the velocity}\label{ss:first}

\begin{thm}[first basic estimate {\cite{MR4538707}}; see {\cite[Lemma~10]{MR4595642}, \cite{KR24}}]\label{t:first}
Let $\we$ be a D-solution of \eqref{NS} in $\Omega_{r_1,r_2}$. Then
\begin{equation}\label{e:first}
|\bw(r_2)-\bw(r_1)|\le C\sqrt{\ln(2+\mu)\,D},\qquad \mu=\frac{1}{r_1m},\qquad m=\max\limits_{r\in[r_1,r_2]}  |\bw(r)|,
\end{equation}
where $C$ is a universal constant.
\end{thm}

The inequality actually proved in \cite{MR4538707} under the name ``first basic estimate'' is $|\bw(r_2)-\bw(r_1)|\le C(1+\mu)\sqrt D$. The logarithmic form \eqref{e:first} follows from it with the help of Lemma~\ref{l:elem} (see \cite[Sect.~3]{MR4595642}). The proof builds on the classical methods of \cite{GW78, MR962096} and on \cite{MR4178923}. In it, Lemma~\ref{l:GW} keeps the pressure, and hence the Bernoulli function $\Phi=p+\frac12|\we|^2$, under control.

Compared with \eqref{e:elem}, the capacity logarithm $\ln(r_2/r_1)$, which is unbounded in the geometry, is replaced by $\ln(2+\mu)$. This quantity is bounded as soon as the circle averages do not vanish on the scale $r_1$. In general \eqref{e:first} cannot be improved. For the flow past an obstacle with small limit velocity $\lambda$, one has $$\int|\nabla\we|^2\le C\frac{\lambda^2}{\ln(2+\frac1\lambda)}$$  (see \cite{FS67,MR4264950}), while the circle means move from $\approx0$ near the body to $\approx\lambda$ at infinity. So the factor $\ln(2+\mu)$ in \eqref{e:first} is attained; see \cite[(1.9)]{MR4595642}.

Theorem~\ref{t:first} is kind of a workhorse. It gives the uniform boundedness and convergence of D-solutions at infinity, the nontriviality of Leray's solutions, the attainment of the prescribed limit velocity for small data, and the existence and uniqueness for the whole-plane problem with compactly supported force. See \cite{MR4538707, MR4264950, MR4360364, MR4595642,KR24} and the references there.

\emph{The point of the present survey is that \eqref{e:first} can be substantially strengthened in three different scenarios.}

\subsubsection*{(a) The asymptotic regime: the second basic estimate}

Far away, the velocity is nearly constant on circles, and the blow-down limit is an Euler flow. This makes the estimate essentially quadratic.

\begin{thm}[second basic estimate {\cite{MR4538707}}; see {\cite[Proposition~14]{MR4595642}}]\label{t:second}
Let $\we_k$ be D-solutions of \eqref{NS} in $\Omega_{r_{1k},r_{2k}}$ with $r_{1k}\to\infty$ and $r_{2k}/r_{1k}\to\infty$. Assume there are vectors $\we_0,\we_\infty$ such that
\[
\max_{S_{r_{1k}}}|\we_k-\we_0|\to0\quad\text{and}\quad \max_{S_{r_{2k}}}|\we_k-\we_\infty|\to0\qquad(k\to\infty).
\]
Then
\begin{equation}\label{e:second}
|\we_0-\we_\infty|\le C\,\frac{D_*}{m},\qquad m=\max\{|\we_0|,|\we_\infty|\},\qquad D_*=\lim_{k\to\infty}\int_{\Omega_{r_{1k},r_{2k}}}|\nabla\we_k|^2 ,
\end{equation}
where $C$ is a universal constant.
\end{thm}

If $D_*\ll m^2$, then $D_*/m=\sqrt{D_*}\cdot\sqrt{D_*}/m\ll\sqrt{D_*}$. So \eqref{e:second} is far better than \eqref{e:first}: the increment is \emph{linear} in the Dirichlet integral rather than proportional to its square root. This is exactly what is needed to compare the prescribed and the actual limit velocity of Leray's solutions \cite{MR4538707, MR4360364}.

\subsubsection*{(b) The disk: the ``unbelievable'' estimate and pointwise bounds}

The second scenario is a solution defined in the whole disk. Then the logarithm disappears completely.

\begin{thm}[{\cite[Theorem~3]{MR4903795}}]\label{t:disk}
Let $\we$ be a D-solution of \eqref{NS} in $B_R$. Then for all $0\le r_1<r_2\le R$,
\begin{equation}\label{e:disk}
|\bw(r_2)-\bw(r_1)|\le C\sqrt{D(r_1,r_2)}\,,
\end{equation}
where $C$ is a universal constant.
\end{thm}

In \cite{MR4903795} this estimate is called ``unbelievable'' because of its simple structure. The mechanism is the two-sided maximum principle for the vorticity, $-\Delta\omega+\we\cdot\nabla\omega=0$, which is available only in the full disk. Estimate \eqref{e:disk} immediately turns into pointwise information, which is a feature that has no analogue for general $W^{1,2}$-functions:
\begin{equation}\label{e:pointwise}
|\we(0)-\bw(R)|\le C\Bigl(\int_{B_R}|\nabla\we|^2\Bigr)^{\frac12},\qquad \sup_{B_{\delta R}}|\we-\bw(R)|\le C_\delta\Bigl(\int_{B_R}|\nabla\we|^2\Bigr)^{\frac12}\quad(0<\delta<1),
\end{equation}
see \cite[Corollaries~4 and~5]{MR4903795}. These statements have analogues in annuli, with the factors $\sqrt{\ln(r_2/r_1)}$ or $\sqrt{\ln(2+\mu)}$ \cite[Corollary~6]{MR4903795}. The pointwise bounds are used in \cite{MR4903795} to obtain the uniform boundedness of Leray's approximating sequences.

\subsubsection*{(c) Small vorticity: the estimates through $D_\omega$}\label{ss:vort}

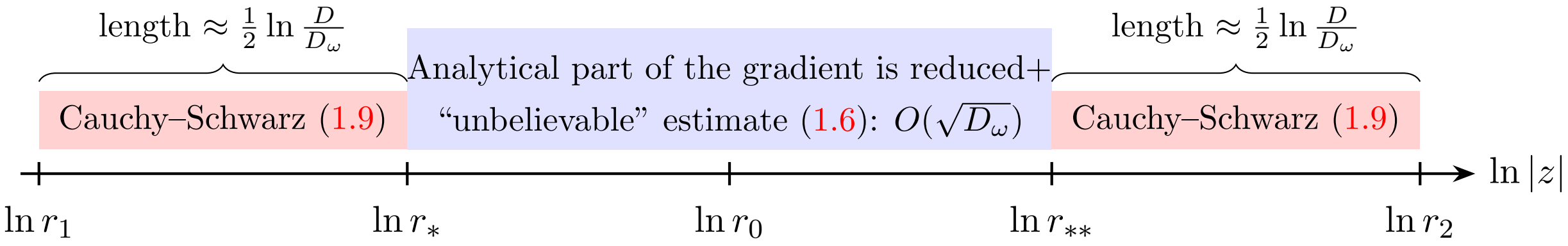
\begin{figure}[t]
\centering
\begin{tikzpicture}[x=0.95cm,y=1cm,>=Stealth]
\draw[->,thick] (-0.2,0)--(15.6,0) node[right] {$\ln|z|$};
\foreach \x/\lab in {0/r_1,4/r_*,7.5/r_0,11/r_{**},15/r_2}{
  \draw[thick] (\x,0.12)--(\x,-0.12) node[below=2pt] {$\ln\lab$};}
\fill[red!18] (0,0.25) rectangle (4,0.85);
\fill[blue!12] (4,0.25) rectangle (11,1.5);
\fill[red!18] (11,0.25) rectangle (15,0.85);
\node[align=center,font=\small] at (2,0.55) {Cauchy--Schwarz \eqref{e:CS}};
\node[align=center,font=\small] at (7.5,0.55) { ``unbelievable'' estimate~(\ref{e:disk}): $O(\sqrt{D_\omega})$};
\node[align=center,font=\small] at (13,0.55) {Cauchy--Schwarz \eqref{e:CS}};
\draw[decorate,decoration={brace,amplitude=5pt}] (0,0.95)--(4,0.95) node[midway,above=5pt,font=\small] {length $\approx\tfrac12\ln\frac{D}{D_\omega}$};
\draw[draw=none] (4,0.6)--(11,0.6) node[midway,above=5pt,font=\small] {Analytical part of the gradient is reduced+};
\draw[decorate,decoration={brace,amplitude=5pt}] (11,0.95)--(15,0.95) node[midway,above=5pt,font=\small] {length $\approx\tfrac12\ln\frac{D}{D_\omega}$};
\end{tikzpicture}
\caption{The three-scale picture behind Theorem~\ref{t:vort}(i) (heuristic). Only the two outer layers of logarithmic length $\approx\frac12\ln(D/D_\omega)$ pay the capacity price.}
\label{fig:scales}
\end{figure}

The third scenario starts from a classical observation. For a divergence-free D-field, only the vorticity moves the circle means: for $0\le\rho_1<\rho_2$,
\begin{equation}\label{e:GWS}
\bw(\rho_1)-\bw(\rho_2)=\frac{1}{2\pi}\int_{\Omega_{\rho_1,\rho_2}}\frac{\omega(z)\,z^\perp}{|z|^2}\,dz,\qquad z^\perp=(-y,x)
\end{equation}
(see \cite[p.~388]{GW78}, \cite[p.~206]{Sazonov99}, and \cite[(1.7)]{KZ26}). So $\omega\equiv0$ forces $\bw(\rho_1)=\bw(\rho_2)$, while the right-hand sides of \eqref{e:first} and \eqref{e:disk} need not vanish. On the other hand, the Cauchy--Schwarz inequality applied to \eqref{e:GWS} gives back the capacity logarithm:
\begin{equation}\label{e:CS}
|\bw(\rho_1)-\bw(\rho_2)|\le\Bigl(\frac1{2\pi}\ln\frac{\rho_2}{\rho_1}\Bigr)^{\frac12}\|\omega\|_{L^2(\Omega_{\rho_1,\rho_2})}.
\end{equation}
Equality in this Cauchy--Schwarz inequality requires $\omega(z)$ to be proportional to the angular profile of $z^\perp/|z|^2$, with size $\sim1/|z|$. In other words, the vorticity has to be spread evenly over all the logarithmic scales between $\rho_1$ and $\rho_2$. Figure~\ref{fig:scales} illustrates this. How much of this logarithm survives for genuine solutions? The answer of \cite{KZ26} is: only the logarithm of $D/D_\omega$.

\pagebreak 
\begin{thm}[{\cite[Theorems~4 and~5]{KZ26}}]\label{t:vort}
Let $D$ and $D_\omega$ be computed by~(\ref{D-def}) over $\Omega_{r_1,r_2}$. Then we have: 
\begin{itemize}
\item[\rm(i)] If $\we$ solves \eqref{NS} in $B_R$ and $0\le r_1<r_2\le R$, then
\begin{equation}\label{e:vortdisk}
|\bw(r_2)-\bw(r_1)|\le C\sqrt{\ln\Bigl(2+\frac{D}{D_\omega}\Bigr)D_\omega}\,.
\end{equation}
\item[\rm(ii)] If $\we$ solves \eqref{NS} in $\Omega_{r_1,r_2}$, then
\begin{equation}\label{e:vortann}
|\bw(r_2)-\bw(r_1)|\le C\sqrt{\ln(2+\mu)\ln\Bigl(2+\frac{D}{D_\omega}\Bigr)D_\omega}\,,\qquad \mu=\frac1{r_1m},\quad m=\max_{r\in[r_1,r_2]}|\bw(r)|.
\end{equation}
\end{itemize}
Here in both items $C$ means some universal constant (independent of $\we,\,r_i$, etc.).
\end{thm}

Since $t\mapsto t\ln(2+D/t)$ is increasing, \eqref{e:vortdisk} implies \eqref{e:disk} up to a constant. It also implies the interpolated estimates in which $D$ is replaced by $D_\omega^{\delta}D^{1-\delta}$, $\delta\in(0,1)$ \cite[Corollary~6]{KZ26}. Moreover, $D_\omega$ may be replaced by the variance $\int|\omega-c|^2$ for any $c\in\R$, because constant vorticity does not contribute to \eqref{e:GWS} \cite[Remark~17]{KZ26}.

\emph{Heuristic summary of the proof \eqref{e:vortdisk} in \cite{KZ26}.}  We need to consider the case $D\gg D_\omega$ only.  For a solution $\we=(u,v)$ to (\ref{NS}),  consider a~suitable complexification for the vector $\mathbf{w}\in\R^2$ of the form $\mathbf{w}=u-iv$. Then by the classical 
Cauchy-Pompeiu formula, $\we=\we_A+\we_B$, where $\we_A$ is a~holomorphic (=complex analytic) function in the annulus, and $\we_B$ is generated by vorticity with isometric identity 
$\|\nabla\we_B\|_{L^2(\R^2)}=\sqrt{D_\omega}$.  Now, in the logarithmic variable $\ln|z|$, one splits $[\ln r_1,\ln r_2]$ into a middle part and two outer layers of length $\approx\frac12\ln(D/D_\omega)$. In the middle part 
analytical part of the gradient $\|\nabla\we_A\|_{L^2(\Omega_{r_*,r_{**}})}$ is essentially reduced and becomes comparable with the vorticity part $\sqrt{D_\omega}$, so here we can control average difference by $O(\sqrt{D_\omega})$ through the previous ``unbelievable'' estimate~(\ref{e:disk}). 
In the outer layers \eqref{e:CS} is used, and it costs exactly the factor $\ln(D/D_\omega)$ (see Figure~\ref{fig:scales}\,).

Can the logarithm be removed altogether? In view of the many positive results, the natural conjecture, stated in \cite[Conjecture~7]{KZ26}, was $$|\bw(r_2)-\bw(r_1)|\le C\|\omega\|_{L^2(\Omega_{r_1,r_2})}$$ for solutions in $B_1$. Surprisingly, it fails: there are solutions $\we_k$ in $B_1$ with
\[
\frac{|\bw_k(1)-\we_k(0)|}{\|\omega_k\|_{L^2(B_1)}}\to\infty
\]
(see \cite[Theorem~8]{KZ26}\,). The construction in \cite{KZ26} uses the saddle $\psi_A=xy$. For this family the ratio above grows like $(\ln\ln\frac1{t_0})^{\frac12}$, while $\ln(D/D_\omega)\gtrsim\ln\frac1{t_0}$. So Theorem~8 of \cite{KZ26} disproves the conjecture but leaves a large gap to the upper bound \eqref{e:vortdisk}.

\subsection{The main result: the vorticity estimate is sharp}\label{ss:main}

The main result of this paper closes this gap. The single logarithm in \eqref{e:vortdisk} is quite precise.

\pagebreak

\begin{thm}\label{t:main}
There exist a universal constant $c>0$ and a sequence of solutions $\we_k\in C^\infty(B_1)\cap C(\overline B_1)$ of \eqref{NS} in $B_1$ with finite Dirichlet integrals such that, with $D_k=\int_{B_1}|\nabla\we_k|^2$ and $D_{\omega,k}=\int_{B_1}|\omega_k|^2$,
\begin{equation}\label{e:main1}
c\le D_{\omega,k}\le 1,\qquad \frac{D_k}{D_{\omega,k}}\to\infty,
\end{equation}
and
\begin{equation}\label{e:main2}
|\bw_k(1)-\we_k(0)|\ge c\sqrt{\ln\Bigl(2+\frac{D_k}{D_{\omega,k}}\Bigr)D_{\omega,k}}\qquad\text{for all }k.
\end{equation}
\end{thm}

\begin{cor}\label{c:main}
Let $\Lambda:[2,\infty)\to(0,\infty)$ satisfy $\Lambda(s)/\ln s\to0$ as $s\to\infty$. Then there is no constant $C$ such that
\[
|\bw(1)-\we(0)|\le C\sqrt{\Lambda\bigl(2+D/D_\omega\bigr)D_\omega}
\]
for all solutions of \eqref{NS} in $B_1$ that are smooth in $B_1$, continuous on $\overline B_1$, and have finite Dirichlet integral. The same holds if $D_\omega$ is replaced by the variance $\widetilde D_\omega=\int_{B_1}|\omega-\overline{\omega}_{B_1}|^2$, where $\overline\omega_{B_1}$ is the mean of $\omega$ over $B_1$.
\end{cor}

\begin{figure}[t]
\centering
\begin{tikzpicture}[x=0.95cm,y=1cm,>=Stealth]
\begin{scope}[yshift=-2.7cm]
\draw[->,thick] (-0.2,0)--(15.6,0) node[right] {$\ln|z|$};
\draw[thick] (15,0.12)--(15,-0.12) node[below=2pt] {$0$};
\draw[thick] (9.5,0.12)--(9.5,-0.12) node[below=2pt] {$\tfrac13\ln t_0$};
\draw[thick] (1.5,0.12)--(1.5,-0.12) node[below=2pt] {$\ln\delta=6\ln t_0$};
\foreach \x in {9.5,10.0,...,14.5}{\fill[orange!60] (\x+0.04,0.25) rectangle (\x+0.46,0.75);}
\node[font=\small,align=center] at (4.9,0.5) {$\omega\approx0$ (frozen by the strain), $\ln\frac{D}{D_\omega}\approx 64\ln\frac1{t_0}$};
\draw[decorate,decoration={brace,amplitude=5pt}] (9.5,0.85)--(15,0.85) node[midway,above=5pt,font=\small] {$\omega\sim L^{-\frac12}|z|^{-1}$: equal share on each scale};
\end{scope}
\end{tikzpicture}
\caption{The counterexample of Theorem~\ref{t:main}, where $L=\ln(1/t_0)$. Its vorticity is spread evenly over the scales $t_0^{\frac13}\lesssim|z|\le1$. Each dyadic annulus contributes $\approx L^{-1}$ to $D_\omega$ and $\approx L^{-\frac12}$ to the mean increment. This saturates \eqref{e:CS} on a logarithmic length $\frac13L$, which is comparable with $\ln(D/D_\omega)$.}
\label{fig:scales2}
\end{figure}
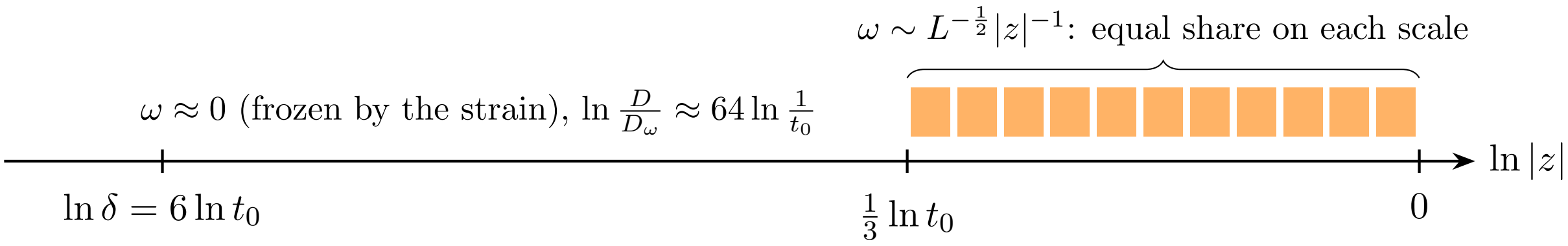

Thus Theorem~\ref{t:vort}(i) is optimal, in the same sense in which \eqref{e:first} is optimal: the logarithmic factor cannot be weakened. Comparing with \eqref{e:CS}, the moral is that \emph{the Navier--Stokes structure reduces the capacity logarithm $\ln(r_2/r_1)$ to $\ln(D/D_\omega)$, but not further.} Figure~\ref{fig:scales2}
shows how the counterexample saturates the Cauchy--Schwarz inequality.

The final ``state of art'' regarding basic estimates for plane steady flows is demonstrated by Table~\ref{tab:landscape}.

\begin{table}[t]
\ 
\centering\small
\renewcommand{\arraystretch}{1.35}
\begin{tabular}{@{}p{3.1cm}p{3.5cm}p{5.4cm}p{3.6cm}@{}}
\toprule
Estimate & Setting & Bound for $|\overline{f}(r_2)-\overline{f}(r_1)|$ & Optimality\\
\midrule
Lemma~\ref{l:elem} & any $f\in W^{1,2}$, annulus & $\bigl(\tfrac1{2\pi}\ln\tfrac{r_2}{r_1}\bigr)^{\frac12}D_f^{\frac12}$ & sharp ($f=\ln|z|$)\\
Lemma~\ref{l:GW} (pressure) & D-solution, annulus & $\tfrac1{2\pi}D$ & no logarithm\\
Theorem~\ref{t:first} & D-solution, annulus & $C\sqrt{\ln(2+\mu)D}$ & sharp in general \cite{MR4264950}\\
Theorem~\ref{t:second} & $r_1{\to}\infty$,\ $r_2/r_1\to\infty$ & $C\,D_*/m$ & linear in $D$\\
Theorem~\ref{t:disk} & D-solution, disk & $C\sqrt D$ & no logarithm\\
Theorem~\ref{t:vort}(i) & D-solution, disk & $C\sqrt{\ln(2+D/D_\omega)D_\omega}$ & \textbf{sharp: Theorem~\ref{t:main}}\\
Theorem~\ref{t:vort}(ii) & D-solution, annulus & $C\sqrt{\ln(2+\mu)\ln(2+D/D_\omega)D_\omega}$ & open (Section~\ref{s:remarks})\\
\bottomrule
\end{tabular}
\caption{The basic estimates for circle means of plane steady flows. For the pressure the left-hand side is $|\overline p(r_2)-\overline p(r_1)|$; otherwise it is $|\bw(r_2)-\bw(r_1)|$.}
\label{tab:landscape}
\end{table}

\subsection{The tool: an existence theorem that does not see the size of the strain}\label{ss:tool}

We look for solutions of the special form
\begin{equation}\label{e:ansatz}
\we=\alpha\www_A+\we_B,\qquad \www_A=\nabla^\perp\psi_A=(-\d_y\psi_A,\d_x\psi_A),\qquad
\we_B(z)=\frac{1}{2\pi i}\int_{B_1}\frac{\omega(\zeta)}{\zeta-z}\,d\zeta .
\end{equation}
Here $\psi_A$ is harmonic and $\alpha\in\R$ is a (huge) parameter. As in \cite{KZ26}, the vector $\we=(u,v)$ is identified with the complex number $u-iv$. The field $\www_A$ is harmonic, divergence-free and curl-free; such motion sometimes is called {\it a~straining flow} 
or  {\it a pure straining flow}; below we will call it simply~{\it a~strain} for brevity. The field $\we_B$ is the Cauchy transform of the vorticity, so $\d_{\bar z}\we_B=\frac{i}{2}\omega$ in $B_1$ (see \cite{GW78}\,). The vorticity equation becomes
\begin{equation}\label{e:vorteq}
-\Delta\omega+\bigl(\alpha\www_A+\we_B\bigr)\cdot\nabla\omega=0\quad\text{in }B_1,\qquad \omega=\omega_1\quad\text{on }\d B_1 ,
\end{equation}
where the boundary datum $\omega_1$ is prescribed in the trace sense: $\omega-\omega_1\in H^1_0(B_1)$.

The following theorem of \cite{KZ26} is the heart of the matter.

\begin{thm}[{\cite[Theorem~9]{KZ26}}]\label{t:exist}
There are universal constants $C_*,C_{**}>0$ with the following property. Let $\psi_A\in C^2(\overline B_1)$ be harmonic, let $\alpha\in\R$, and let $\omega_1\in H^1(B_1)$ satisfy
\begin{equation}\label{e:exist-hyp}
\|\omega_1\|_{L^2(B_1)}\le C_*,\qquad \www_A\cdot\nabla\omega_1\equiv0\ \text{ in }B_1 .
\end{equation}
Then there is $\omega\in H^1(B_1)$ with $\ooo:=\omega-\omega_1\in H^1_0(B_1)$ which solves \eqref{e:vorteq} in the weak sense:
\begin{equation}\label{e:weak}
\int_{B_1}\nabla\omega\cdot\nabla\eta=\alpha\int_{B_1}\ooo\,\www_A\cdot\nabla\eta+\int_{B_1}\omega\,\we_B\cdot\nabla\eta\qquad\text{for all }\eta\in H^1_0(B_1),
\end{equation}
and satisfies the bound
\begin{equation}\label{e:apriori}
\|\nabla\omega\|_{L^2(B_1)}\le C_{**}\bigl(\|\omega_1\|_{L^4(B_1)}\|\omega_1\|_{L^2(B_1)}+\|\nabla\omega_1\|_{L^2(B_1)}\bigr).
\end{equation}
\end{thm}

The weak form \eqref{e:weak} is the one used in the proof in \cite[Sect.~4, (4.2)]{KZ26}. By Lemma~\ref{l:weakeq} below it is equivalent to the formulation with $\omega$ in place of $\ooo$ in the $\alpha$-term.

\medskip
\noindent\textbf{Why this is surprising.} The right-hand side of \eqref{e:apriori} \emph{does not depend on $\alpha$}. One may let the strain $\alpha\www_A$ be as large as one likes, and the vorticity stays bounded in $H^1$ by its boundary data alone. The reason is a beautiful cancellation. When \eqref{e:weak} is tested with $\eta=\ooo$, the largest term
\[
\alpha\int_{B_1}\ooo\,\www_A\cdot\nabla\ooo=\frac{\alpha}{2}\int_{B_1}\www_A\cdot\nabla(\ooo^2)=0
\]
vanishes identically, because $\www_A$ is divergence-free and $\ooo$ vanishes on the boundary. The boundary datum is invisible to the strain, because $\www_A\cdot\nabla\omega_1=0$.

\medskip
\noindent\textbf{A second test function, and a second surprise.} The strain $\www_A$ is not only solenoidal but also \emph{potential}: $\www_A=\nabla\varphi_A$, where $\varphi_A$ is the harmonic conjugate of $\psi_A$. So a single field is simultaneously the skew gradient of $\psi_A$ and the gradient of $\varphi_A$. We test \eqref{e:weak} with $\eta=\varphi_A\ooo$. Now the $\alpha$-term does not vanish; it becomes \emph{coercive}:
\begin{equation}\label{e:coercive}
\alpha\int_{B_1}\ooo\,\www_A\cdot\nabla(\varphi_A\ooo)=\frac{\alpha}{2}\int_{B_1}|\www_A|^2\,\ooo^2 .
\end{equation}
Combined with the $\alpha$-independent bound \eqref{e:apriori}, this gives
\[
\int|\www_A|^2\ooo^2\lesssim\alpha^{-1}
\]
(Lemma~\ref{l:weighted}). In other words, \emph{a strong strain freezes the vorticity on the streamlines}: away from the stagnation point of $\www_A$, the~oscillation of $\omega$ along the level sets of~$\psi_A$ is small, and, consequently, $\omega$ is close to the transported boundary datum $\omega_1$.

The price of a large $\alpha$ is a large Dirichlet integral, $D\approx\alpha^2\|\nabla\www_A\|^2_{L^2}$. But in \eqref{e:vortdisk} the Dirichlet integral enters only through $\ln(D/D_\omega)\approx2\ln\alpha$. \emph{The logarithm is forgiving}: every polynomial choice $\alpha=t_0^{-N}$ costs only a constant factor.

\begin{figure}[t]
\centering
\begin{tikzpicture}[x=3.4cm,y=0.55cm,>=Stealth]
\fill[orange!25] plot[domain=0:1.5,samples=100] (\x,{cos(\x r)^(-2/3)}) -- (1.5,0) -- (0,0) -- cycle;
\draw[->] (0,0)--(1.9,0) node[right] {$u=n\theta$};
\draw[->] (0,0)--(0,8.3);
\draw[dashed] (1.5708,0)--(1.5708,8) ;
\node[below] at (1.5708,0) {$\frac{\pi}{2}$};
\node[below] at (0,0) {$0$};
\draw[thick,red!70!black,domain=0:1.445,samples=100] plot (\x,{1/cos(\x r)});
\draw[thick,blue!70!black,domain=0:1.50,samples=100] plot (\x,{cos(\x r)^(-2/3)});
\node[red!70!black,right,font=\small] at (1.62,7.8) {$n=2$: $(\cos u)^{-1}$, $\int=\infty$};
\node[blue!70!black,right,font=\small] at (1.62,4.6) {$n=3$: $(\cos u)^{-\frac23}$, $\int<\infty$};
\end{tikzpicture}
\caption{The angular weight $(\cos n\theta)^{-\frac2n}$ in $\int\psi_A^{-\frac2n}$ for $\psi_A=\re z^n$. For the saddle $xy$ ($n=2$, up to a rotation) it is borderline non-integrable. This produces the $\ln\ln$ loss of \cite{KZ26} (heuristic explanation; see Remark~\ref{r:xy}). For $n=3$ it is integrable, 
which is why the cubic strain produces  the single logarithm.}
\label{fig:angular}
\end{figure}
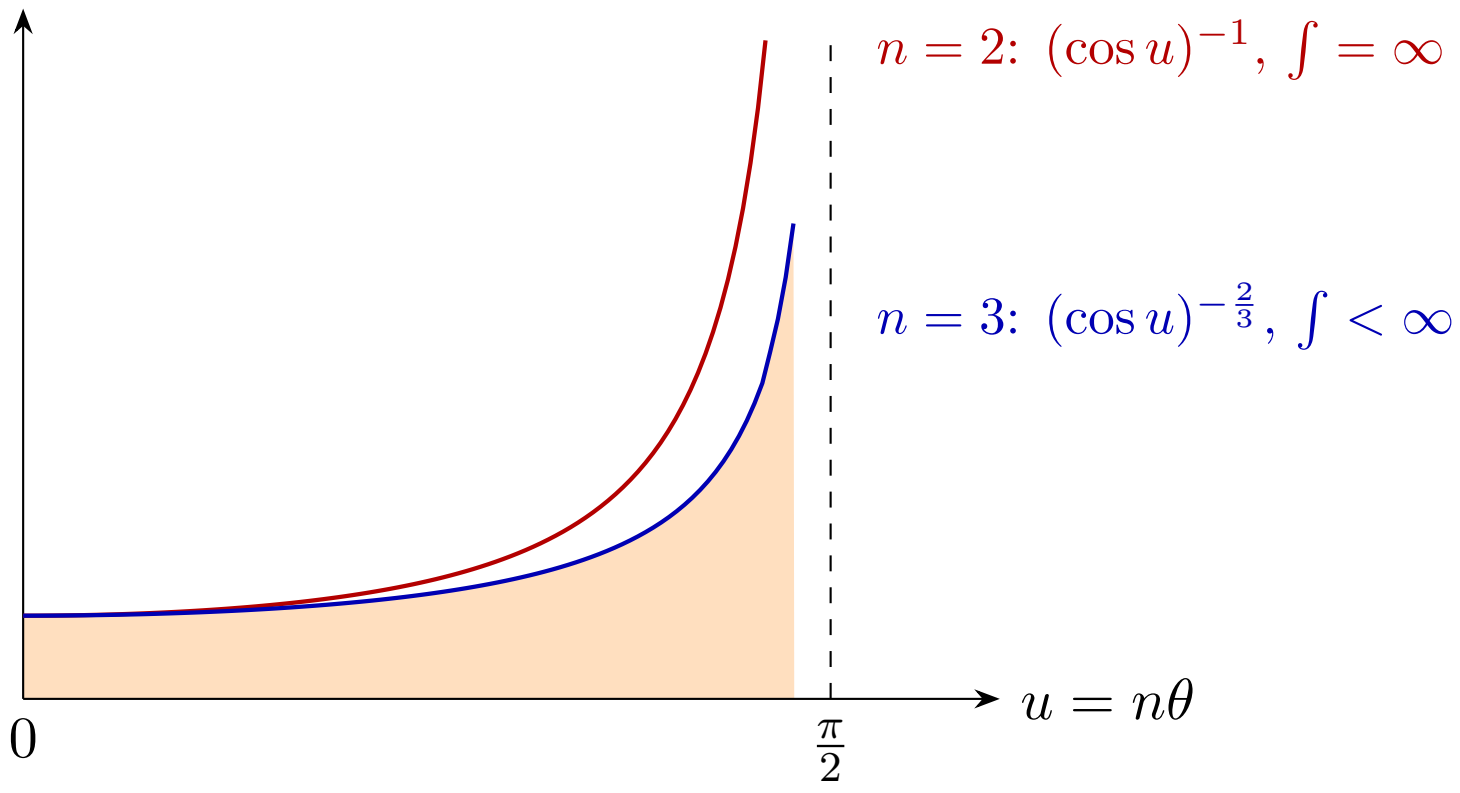

\medskip
\noindent\textbf{Why the cubic strain.} The construction of \cite{KZ26} uses the saddle $\psi_A=xy$. We use the \emph{monkey saddle} $\psi_A=\re z^3$, whose six sectors are shown in Figure~\ref{fig:monkey}. The boundary datum $\omega_1$ is constant on the level lines of $\psi_A$, which are the streamlines of $\www_A$. It has the profile $\omega_1\sim\psi_A^{-\frac13}$ on $\{\psi_A>t_0\}$, inside the sector $|\theta|<\pi/6$. In polar coordinates $\psi_A^{-\frac13}=|z|^{-1}(\cos3\theta)^{-\frac13}$. So $\omega_1$ has exactly the radial profile $|z|^{-1}$ that generates kind of \eqref{e:CS}, and the angular weight $(\cos3\theta)^{-\frac23}$ in $\int\omega_1^2$ is \emph{integrable}. For the quadratic saddle the same recipe gives the weight $(\cos2\theta)^{-1}$, which lies exactly at the borderline of integrability (Figure~\ref{fig:angular}). This is the origin of the $\ln\ln$ loss in \cite{KZ26}; see Section~\ref{s:remarks}.

\begin{figure}[t]
\centering
\begin{tikzpicture}[scale=3.1,>=Stealth]
\begin{scope}
\clip (0,0) circle (1);
\fill[orange!35] plot[domain=-29.9:29.9,samples=150]
   ({(0.01/cos(3*\x))^(1/3)*cos(\x)},{(0.01/cos(3*\x))^(1/3)*sin(\x)})
   -- plot[domain=27.8:-27.8,samples=150]
   ({(0.25/cos(3*\x))^(1/3)*cos(\x)},{(0.25/cos(3*\x))^(1/3)*sin(\x)}) -- cycle;
\foreach \k/\dir in {0/{>},1/{<},2/{>},3/{<},4/{>},5/{<}}{
 \foreach \t in {0.01,0.06,0.18,0.4,0.7}{
  \pgfmathsetmacro{\D}{acos(\t/2.197)/3}
  \draw[blue!60!black,thin,rotate=60*\k,
    postaction={decorate},decoration={markings,mark=at position 0.5 with {\arrow{\dir}}}]
    plot[domain=-\D:\D,samples=120]
    ({(\t/cos(3*\x))^(1/3)*cos(\x)},{(\t/cos(3*\x))^(1/3)*sin(\x)});
 }}
\end{scope}
\draw[thick] (0,0) circle (1);
\foreach \a in {30,90,150,210,270,330}{\draw[dashed,gray] (0,0)--(\a:1.08);}
\fill (0,0) circle (0.012);
\node[font=\small] at (30:1.22) {$\theta=\frac{\pi}{6}$};
\node[font=\small] at (-30:1.24) {$\theta=-\frac{\pi}{6}$};
\node[font=\small] at (0:1.17) {$S$};
\node[font=\small] at (60:1.12) {$\psi_A<0$};
\node[font=\small] at (120:1.12) {$\psi_A>0$};
\node[font=\small,left] at (180:1.03) {$\psi_A<0$};
\draw[->] (1.25,0.45) node[right,font=\small,align=left] {$\supp\omega_1\subset\{t_0\le\psi_A\le\frac14\}\cap S$} -- (0.45,0.12);
\draw[->] (1.25,-0.45) node[right,font=\small,align=left] {streamlines of $\www_A$\\$=$ level lines of $\psi_A=r^3\cos3\theta$} -- (0.88,-0.30);
\end{tikzpicture}
\caption{The monkey saddle $\psi_A=\re z^3$ in $B_1$. The level lines of $\psi_A$ are the streamlines of the strain $\www_A=\nabla^\perp\psi_A$, and the direction of the flow alternates from sector to sector. The boundary datum $\omega_1$ is constant on these lines and is supported in the shaded crescent inside the sector $S=\{|\theta|<\pi/6\}$; here $t_0=0.01$. On this crescent $\omega_1\approx L^{-\frac12}\psi_A^{-\frac13}=L^{-\frac12}r^{-1}(\cos3\theta)^{-\frac13}$, where, recall, $L=\ln(1/t_0)$.}
\label{fig:monkey}
\end{figure}
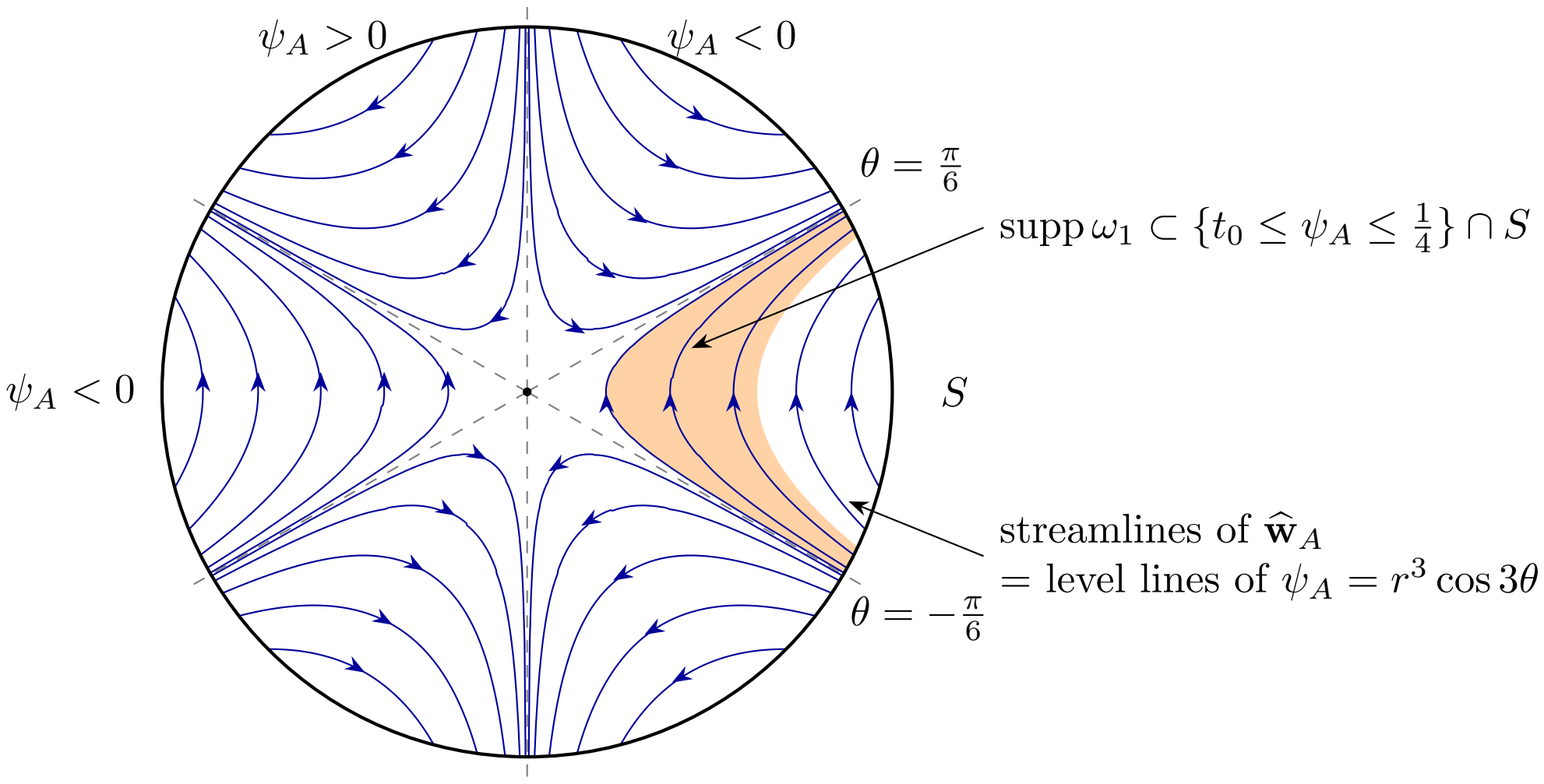

\medskip
\noindent\textbf{Organization.} Section~\ref{s:prel} collects the facts about the ansatz \eqref{e:ansatz}: the Cauchy transform, the fact that the resulting fields are genuine solutions, and an exact formula for $\bw(1)-\we(0)$. Section~\ref{s:weighted} proves the weighted identity behind \eqref{e:coercive}. Section~\ref{s:cubic} is the geometry of the monkey saddle. Section~\ref{s:proof} proves Theorem~\ref{t:main} and Corollary~\ref{c:main}. Section~\ref{s:remarks} contains remarks and open questions.

\medskip
\noindent\textbf{Conventions.} Below $C,c$ denote positive \emph{universal} constants whose values may change from line to line. All norms are over $B_1$ unless indicated otherwise. We write $$\II(g):=\int_{B_1}g(z)\,z^\perp|z|^{-2}\,dz,$$
where for {\it plane} integrals $\int\,dz$ means the integral with respect to the~usual $2$-dimensional Lebesgue measure. 

\section{Preliminaries on the profile flows}\label{s:prel}

Throughout this section $\psi_A\in C^2(\overline B_1)$ is harmonic and $\www_A=\nabla^\perp\psi_A=(-\d_y\psi_A,\d_x\psi_A)$. Then $\www_A\in C^1(\overline B_1)\cap C^\infty(B_1)$ is harmonic, and
\begin{equation}\label{e:wA}
\div\www_A=0,\qquad \d_y(\www_A)_1-\d_x(\www_A)_2=-\Delta\psi_A=0 .
\end{equation}
In particular, the vorticity of $\www_A$ vanishes. Moreover, the field $\www_A$ is curl-free in the sense $\d_y(\www_A)_1=\d_x(\www_A)_2$, so in the disk it has a potential:
\begin{equation}\label{e:phiA}
\www_A=\nabla\varphi_A,\qquad \varphi_A(z):=\int_0^1\www_A(sz)\cdot z\,ds\in C^1(\overline B_1).
\end{equation}
The function $\varphi_A$ is the harmonic conjugate of $\psi_A$ vanishing at $0$.

\begin{lemma}[the Cauchy transform]\label{l:cauchy}
Let $\omega\in L^4(B_1)$, extended by zero outside $B_1$, and let $\we_B$ be defined by \eqref{e:ansatz}. Then:
\begin{itemize}
\item[\rm(a)] $\we_B\in C(\R^2)$, and $|\we_B(z)|\le\kappa\|\omega\|_{L^4(B_1)}$ for all $z\in\R^2$, with $\kappa=\frac{(3\pi)^{\frac34}}{2\pi}<1$;
\item[\rm(b)] $\d_{\bar z}\we_B=\frac i2\,\omega$ in $\mathcal D'(\R^2)$. Equivalently, in real notation $\we_B=(u_B,v_B)$, we have $\div\we_B=0$ and $\d_yu_B-\d_xv_B=\omega$ in $\mathcal D'(\R^2)$;
\item[\rm(c)] if in addition $\omega\in L^2(B_1)$, then $\nabla\we_B\in L^2(\R^2)$ and $\|\nabla\we_B\|_{L^2(\R^2)}=\|\omega\|_{L^2(B_1)}$;
\item[\rm(d)] $\we_B(0)-\overline{\we_B}(1)=\frac1{2\pi}\II(\omega)$, where $$\II(\omega)=\int_{B_1}\omega(z)\,z^\perp|z|^{-2}\,dz.$$
\end{itemize}
\end{lemma}

\begin{proof}
(a) For every $z\in\R^2$, the integral $\int_{B_1}|\zeta-z|^{-\frac43}d\zeta$ does not exceed the same integral over the disk of area $\pi$ centred at $z$, because the integrand is radially decreasing about $z$. Hence it is at most $2\pi\int_0^1\rho^{-\frac13}d\rho=3\pi$. 
Then Hölder's inequality gives $$|\we_B(z)|\le\frac{(3\pi)^{\frac34}}{2\pi}\|\omega\|_{L^4}.$$ For continuity,
\[
|\we_B(z)-\we_B(z')|\le\frac{1}{2\pi}\|\omega\|_{L^4}\Bigl\|\frac1{\zeta-z}-\frac1{\zeta-z'}\Bigr\|_{L^{\frac43}(B_1,d\zeta)}\to0\qquad(z'\to z),
\]
by the continuity of translations in $L^{\frac43}_{\rm loc}$ applied to $1/\zeta\in L^{\frac43}_{\rm loc}(\R^2)$.

(b) Since $\d_{\bar z}\bigl(\frac{1}{\pi(z-\zeta)}\bigr)=\delta_\zeta$, for $\phi\in C^\infty_c(\R^2)$ we have $\int\frac{\d_{\bar z}\phi(z)}{\zeta-z}\,dz=\pi\phi(\zeta)$. Fubini's theorem applies, since $\omega\in L^1$ and the kernel is locally integrable. It gives 
$$\langle\d_{\bar z}\we_B,\phi\rangle=-\frac{1}{2\pi i}\int\omega(\zeta)\,\pi\phi(\zeta)\,d\zeta=\frac i2\int\omega\phi.$$ Writing $\we_B=u_B-iv_B$, we get $$2\d_{\bar z}\we_B=(\d_xu_B+\d_yv_B)+i(\d_yu_B-\d_xv_B),$$ and the real form follows.

(c) This is \cite[Lemma~11]{KZ26}; see also \cite{AIM09}. It is the $L^2$-isometry of the Beurling transform, since $\d_z\we_B$ is the Beurling transform of $\d_{\bar z}\we_B$, combined with the identity $$|\nabla u|^2+|\nabla v|^2=2(|\d_z\we|^2+|\d_{\bar z}\we|^2)$$ for $\we=u-iv$.

(d) By (a), $\int_0^{2\pi}\!\int_{B_1}|\omega(\zeta)||\zeta-e^{i\theta}|^{-1}d\zeta\,d\theta<\infty$, so Fubini's theorem applies:
\[
\overline{\we_B}(1)=\frac{1}{2\pi i}\int_{B_1}\omega(\zeta)\Biggl[\frac1{2\pi}\int_0^{2\pi}\frac{d\theta}{\zeta-e^{i\theta}}\Biggr]d\zeta .
\]
For $|\zeta|<1$ the bracket equals $\frac{1}{2\pi i}\oint_{|z|=1}\frac{dz}{z(\zeta-z)}$. This is the sum of the residues $1/\zeta$ at $z=0$ and $-1/\zeta$ at $z=\zeta$, that is, $0$. Hence $\overline{\we_B}(1)=0$ and
\[
\we_B(0)-\overline{\we_B}(1)=\frac1{2\pi i}\int_{B_1}\frac{\omega(\zeta)}{\zeta}\,d\zeta=\frac{1}{2\pi}\int_{B_1}\omega(\zeta)\frac{-i\bar\zeta}{|\zeta|^2}\,d\zeta .
\]
For $\zeta=\xi+i\eta$, the complex number $-i\bar\zeta=-\eta-i\xi$ corresponds to the vector $(-\eta,\xi)=\zeta^\perp$ under our identification $(u,v)\leftrightarrow u-iv$.
\end{proof}

Note that (d) is formula \eqref{e:GWS} with $\rho_1=0$, $\rho_2=1$, proved here directly for the fields under consideration.

\begin{lemma}\label{l:weakeq}
Let $\omega_1\in H^1(B_1)$ satisfy $\www_A\cdot\nabla\omega_1=0$ a.e. in $B_1$. Then $\int_{B_1}\omega_1\www_A\cdot\nabla\eta=0$ for all $\eta\in H^1_0(B_1)$. Consequently, for $\omega=\omega_1+\ooo$ with $\ooo\in H^1_0(B_1)$, identity \eqref{e:weak} holds if and only if
\begin{equation}\label{e:weak2}
\int_{B_1}\nabla\omega\cdot\nabla\eta=\int_{B_1}\omega\,(\alpha\www_A+\we_B)\cdot\nabla\eta\qquad\text{for all }\eta\in H^1_0(B_1).
\end{equation}
\end{lemma}

\begin{proof}
For $\eta\in C_c^\infty(B_1)$ we have $\omega_1\www_A\in W^{1,2}_{\rm loc}(B_1)$ and $\div(\omega_1\www_A)=\www_A\cdot\nabla\omega_1+\omega_1\div\www_A=0$. Hence $\int\omega_1\www_A\cdot\nabla\eta=-\int\eta\,\div(\omega_1\www_A)=0$. The functional $\eta\mapsto\int\omega_1\www_A\cdot\nabla\eta$ is continuous on $H^1_0(B_1)$, and $C^\infty_c(B_1)$ is dense there.
\end{proof}

\begin{lemma}[the profile flows are genuine solutions]\label{l:NS}
Let $\alpha\in\R$ and let $\omega\in H^1(B_1)$ satisfy \eqref{e:weak2} for all $\eta\in C^\infty_c(B_1)$. Put $\we=(u,v)=\alpha\www_A+\we_B$, with $\we_B$ defined by \eqref{e:ansatz}. Then:
\begin{itemize}
\item[\rm(i)] $\omega\in C^\infty(B_1)$ and $\we\in C^\infty(B_1)\cap C(\overline B_1)$; moreover $\div\we=0$ and $\d_yu-\d_xv=\omega$ in $B_1$;
\item[\rm(ii)] there is $p\in C^\infty(B_1)$ such that $(\we,p)$ satisfies \eqref{NS} in $B_1$ in the classical sense;
\item[\rm(iii)] $\int_{B_1}|\nabla\we|^2\le2\alpha^2\|\nabla\www_A\|^2_{L^2(B_1)}+2\|\omega\|^2_{L^2(B_1)}<\infty$;
\item[\rm(iv)] $\we(0)-\bw(1)=\dfrac1{2\pi}\II(\omega)$.
\end{itemize}
\end{lemma}

\begin{proof}
(i) Since $\omega\in H^1(B_1)\subset L^q(B_1)$ for all $q<\infty$, Lemma~\ref{l:cauchy} and \eqref{e:wA} give $\we\in L^\infty(B_1)\cap W^{1,2}(B_1)\cap C(\overline B_1)$, $\div\we=0$, and $\d_yu-\d_xv=\omega$ in $\mathcal D'(B_1)$. The product $\omega\we$ lies in $W^{1,1}(B_1)$ with $\div(\omega\we)=\we\cdot\nabla\omega\in L^2(B_1)$. Therefore \eqref{e:weak2} means $\Delta\omega=\we\cdot\nabla\omega$ in $\mathcal D'(B_1)$, with right-hand side in $L^2$. By interior $L^2$-regularity \cite[Theorem~8.8]{GT01}, $\omega\in H^2_{\rm loc}(B_1)$, hence $\omega\in W^{1,q}_{\rm loc}(B_1)$ for all $q<\infty$.

We now bootstrap. Assume $\omega\in W^{k,q}_{\rm loc}(B_1)$ for some $k\ge1$ and all $q<\infty$.
\begin{itemize}
\item By (b) of Lemma~\ref{l:cauchy}, $\Delta\we_B=4\d_z\d_{\bar z}\we_B=2i\,\d_z\omega\in W^{k-1,q}_{\rm loc}(B_1)$. Interior $L^q$-regularity for the Laplacian \cite[Chapter~9]{GT01} then gives $\we_B\in W^{k+1,q}_{\rm loc}(B_1)$. Write $\we_B$ locally as the Newtonian potential of a cut-off of $\Delta\we_B$ plus a harmonic function. Since $\www_A$ is smooth in $B_1$, also $\we\in W^{k+1,q}_{\rm loc}(B_1)$.
\item Consequently $\we\cdot\nabla\omega\in W^{k-1,q}_{\rm loc}(B_1)$, and the same regularity theory gives $\omega\in W^{k+1,q}_{\rm loc}(B_1)$.
\end{itemize}
By induction $\omega,\we\in C^\infty(B_1)$.

(ii) For smooth divergence-free $\we=(u,v)$ with vorticity $\omega=\d_yu-\d_xv$ one checks directly that
\[
\Delta\we=-\nabla^\perp\omega\qquad\text{and}\qquad (\we\cdot\nabla)\we=\nabla\tfrac12|\we|^2-\omega\we^\perp,\qquad \we^\perp=(-v,u).
\]
Hence $-\Delta\we+(\we\cdot\nabla)\we=-\mathbf G+\nabla\frac12|\we|^2$ with $\mathbf G=-\nabla^\perp\omega+\omega\we^\perp=(\d_y\omega-\omega v,\,-\d_x\omega+\omega u)$. Then
\[
\d_xG_2-\d_yG_1=-\Delta\omega+\div(\omega\we)=-\Delta\omega+\we\cdot\nabla\omega=0\qquad\text{in }B_1 .
\]
Since $B_1$ is simply connected, $\mathbf G=\nabla\Phi$ for some $\Phi\in C^\infty(B_1)$. Then $p:=\Phi-\frac12|\we|^2$ solves \eqref{NS}. Note that the recovered Bernoulli pressure $\Phi=p+\frac12|\we|^2$ satisfies the classical identity $\nabla\Phi=-\nabla^\perp\omega+\omega\we^\perp$.

(iii) follows from Lemma~\ref{l:cauchy}(c). For (iv), note that $\www_A$ is harmonic in $B_1$ and continuous on $\overline B_1$, so $\overline{\www_A}(1)=\www_A(0)$. Now apply Lemma~\ref{l:cauchy}(d).
\end{proof}

\begin{rem}
Lemma~\ref{l:NS} makes precise the statement ``it is easy to check that $\we$ satisfies (NS)'' made after \cite[(1.12)]{KZ26}. The solutions are smooth inside $B_1$ and continuous up to the boundary, so Theorem~\ref{t:vort}(i) with $R=r_2=1$, $r_1=0$ applies to them.
\end{rem}

\section{A weighted energy identity: the strain freezes the vorticity}\label{s:weighted}

Replacing $C_*$ in Theorem~\ref{t:exist} by $\min\{C_*,\frac12\}$ keeps the theorem true. \textbf{From now on we assume $C_*\le\frac12$.}

\begin{lemma}\label{l:weighted}
Let $\psi_A,\alpha,\omega_1$ satisfy the hypotheses of Theorem~\ref{t:exist} with $\alpha>0$, and let $\omega=\omega_1+\ooo$ be the solution given there. Let $\varphi_A$ be defined by \eqref{e:phiA}, and put
\[
K_A=\|\www_A\|_{L^\infty(B_1)}+\|\varphi_A\|_{L^\infty(B_1)},\qquad M=\|\omega_1\|_{L^4(B_1)}+\|\nabla\omega_1\|_{L^2(B_1)} .
\]
Then:
\begin{itemize}
\item[\rm(i)] the identity
\begin{equation}\label{e:identity}
\frac{\alpha}{2}\int_{B_1}|\www_A|^2\,\ooo^{\,2}=\int_{B_1}\nabla\omega\cdot\nabla(\varphi_A\ooo)-\int_{B_1}\omega\,\we_B\cdot\nabla(\varphi_A\ooo)
\end{equation}
holds;
\item[\rm(ii)] we have $\|\nabla\ooo\|_{L^2}+\|\ooo\|_{L^4}\le 2(C_{**}+1)M$ and
\begin{equation}\label{e:weighted}
\int_{B_1}|\www_A|^2\,\ooo^{\,2}\le\frac{C}{\alpha}\,K_A\,M^2(1+M),
\end{equation}
where $C$ depends only on the constant $C_{**}$ of Theorem~\ref{t:exist}, that is, $C$ is universal.
\end{itemize}
\end{lemma}

\begin{proof}
(i) Since $\varphi_A\in C^1(\overline B_1)$, the function $\eta=\varphi_A\ooo$ belongs to $H^1_0(B_1)$, and $\nabla\eta=\ooo\,\www_A+\varphi_A\nabla\ooo$ by \eqref{e:phiA}. Hence
\[
\int_{B_1}\ooo\,\www_A\cdot\nabla\eta=\int_{B_1}|\www_A|^2\ooo^{\,2}+\frac12\int_{B_1}\varphi_A\www_A\cdot\nabla(\ooo^{\,2}).
\]
Since $\ooo^{\,2}\in W^{1,1}(B_1)$ and $\varphi_A\www_A\in C^1(\overline B_1)$ with $\div(\varphi_A\www_A)=\nabla\varphi_A\cdot\www_A+\varphi_A\div\www_A=|\www_A|^2$, integrating by parts, we obtain
\[
\int_{B_1}\varphi_A\www_A\cdot\nabla(\ooo^{\,2})=-\int_{B_1}|\www_A|^2\ooo^{\,2}.
\]
Thus $\alpha\int\ooo\,\www_A\cdot\nabla\eta=\frac\alpha2\int|\www_A|^2\ooo^{\,2}$ (which is exactly~\eqref{e:coercive}\,). Inserting this into \eqref{e:weak} gives \eqref{e:identity}.

\medskip
(ii) By \eqref{e:apriori} and $\|\omega_1\|_{L^2}\le C_*\le1$, we have $\|\nabla\omega\|_{L^2}\le C_{**}M$, hence $\|\nabla\ooo\|_{L^2}\le(C_{**}+1)M$. Since $\ooo\in H^1_0(B_1)$, we use two inequalities. The first is Poincaré's inequality with the first Dirichlet eigenvalue $j_{0,1}^2>4$ of $B_1$. The second is Ladyzhenskaya's inequality $\|g\|_{L^4}^4\le2\|g\|_{L^2}^2\|\nabla g\|_{L^2}^2$ \cite{Lad69}, applied to the zero extension of~$\ooo$. Together they give
\[
\|\ooo\|_{L^2}\le\tfrac12\|\nabla\ooo\|_{L^2},\qquad \|\ooo\|_{L^4}\le2^{\frac14}\|\ooo\|_{L^2}^{\frac12}\|\nabla\ooo\|_{L^2}^{\frac12}\le\|\nabla\ooo\|_{L^2}.
\]
Hence $\|\omega\|_{L^2}\le1+(C_{**}+1)M$, and by Lemma~\ref{l:cauchy}(a), $\|\we_B\|_{L^\infty}\le\|\omega\|_{L^4}\le(C_{**}+2)M$. Finally, $$\|\nabla(\varphi_A\ooo)\|_{L^2}\le\|\www_A\|_\infty\|\ooo\|_{L^2}+\|\varphi_A\|_\infty\|\nabla\ooo\|_{L^2}\le K_A\|\nabla\ooo\|_{L^2}.$$ Applying the Cauchy--Schwarz inequality to the right-hand side of \eqref{e:identity}, we get
\[
\frac\alpha2\int|\www_A|^2\ooo^{\,2}\le\bigl(\|\nabla\omega\|_{L^2}+\|\omega\|_{L^2}\|\we_B\|_{L^\infty}\bigr)K_A\|\nabla\ooo\|_{L^2}\le C K_A M^2(1+M).\qedhere
\]
\end{proof}

\begin{rem}
The test function $\eta=\ooo$ annihilates the $\alpha$-term and yields the $\alpha$-independent bound \eqref{e:apriori}. The test function $\eta=\varphi_A\ooo$ turns the same term into the positive quantity \eqref{e:coercive}. Both facts rest on the double nature of the strain, $\www_A=\nabla^\perp\psi_A=\nabla\varphi_A$. Estimate \eqref{e:weighted} degenerates only near the zeros of $\www_A$. For $\psi_A=\re z^3$ this is the single point $z=0$, where $|\www_A|=3|z|^2$.
\end{rem}

\section{The geometry of the monkey saddle}\label{s:cubic}

From now on
\[
\psi_A=\re z^3=r^3\cos3\theta,\qquad \varphi_A=\ima z^3=3x^2y-y^3,\qquad \www_A=\nabla^\perp\psi_A=\nabla\varphi_A=(6xy,\,3x^2-3y^2).
\]
In complex notation $\www_A=-3iz^2$. We have
\begin{equation}\label{e:wAcubic}
|\www_A|=3r^2,\qquad \|\www_A\|_{L^\infty(B_1)}=3,\qquad \|\varphi_A\|_{L^\infty(B_1)}=1,\qquad K_A=4,\qquad \|\nabla\www_A\|_{L^2(B_1)}=6\sqrt\pi .
\end{equation}
The last identity follows from $|\nabla\www_A|^2=2|\d_z(-3iz^2)|^2=72r^2$ and $\int_{B_1}72r^2=36\pi$. Let
\[
S=\{z=re^{i\theta}:\ 0<r<1,\ |\theta|<\pi/6\}
\]
be the sector where $\psi_A>0$ that is symmetric with respect to the $x$-axis (see Figure~\ref{fig:monkey}). For a function $f:\R\to[0,\infty)$, we introduce a~corresponding function of two variables $\sigma_f:B_1\subset\R^2\to\R$ putting
$$
\sigma_f(z):=\begin{cases}
			f(\psi_A(z)),\quad & \mbox{if \ }z\in S; \\[4pt]
			\sigma_f(z)=0,& z\in B_1\setminus S.\\
		\end{cases}
$$
Since by construction the function $\sigma_f(z)$  is constant on level sets of $\psi_A$, its plane integrals can be calculated  through the corresponding one-dimensional integrals by Coarea formula, etc. Namely, we have the following result (which is a~direct analog of Lemma~14 from~\cite{KZ26} formulated for the~case of quadratic stream function~$xy$). 
\begin{lemma}\label{l:coords}
Let $f:\R\to[0,\infty)$ be bounded and measurable with $f=0$ on $(-\infty,t_0]\cup[\frac14,\infty)$ for some $t_0\in(0,\frac14)$. Put
\[
J_2=\int_0^{\frac14}f(t)^2t^{-\frac13}\,dt,\qquad J_1=\int_0^{\frac14}f(t)\,t^{-\frac23}\,dt .
\]
Then
\begin{align}
\tfrac{4}{15}J_2\le\|\sigma_f\|_{L^2(B_1)}^2&\le\tfrac{\pi}{3}J_2, \label{e:L2}\\
\tfrac{2\sqrt3}{15}J_1\le|\II(\sigma_f)|&\le\tfrac{\pi}{6}J_1, \label{e:I}\\
\int_{B_1}\sigma_f\le\tfrac\pi3\int_0^{\frac14}f(t)\,&t^{-\frac13}\,dt. \label{e:mean}
\end{align}
\end{lemma}

\begin{proof}
The map $(t,\theta)\mapsto z=(t/\cos3\theta)^{\frac13}e^{i\theta}$ is a smooth diffeomorphism of $(0,\infty)\times(-\frac\pi6,\frac\pi6)$ onto the infinite sector $\{|\arg z|<\frac\pi6\}$. Its inverse is $z\mapsto(\psi_A(z),\arg z)$. Since $r=(t/\cos3\theta)^{\frac13}$, we have $r\,\d_tr=\frac13t^{-\frac13}(\cos3\theta)^{-\frac23}$, that is,
\[
dx\,dy=\tfrac13\,t^{-\frac13}(\cos3\theta)^{-\frac23}\,dt\,d\theta .
\]
The preimage of $S$ is $\{0<t<1,\ |\theta|<\Theta(t)\}$ with $\Theta(t)=\frac13\arccos t$, because $r<1$ if and only if $\cos3\theta>t$. Set
\[
G_\beta(t)=\int_{-\Theta(t)}^{\Theta(t)}(\cos3\theta)^{-\beta}\,d\theta,\qquad 0<\beta<1 .
\]
For $0<t\le\frac14$, we have $\Theta(t)\ge\Theta(\frac14)>\frac25$, because $\cos\frac65>\frac14$. Using the concavity bound $\cos u\ge1-\frac{2u}{\pi}$ on $[0,\frac\pi2]$, we get
\begin{equation}\label{e:Gbeta}
\tfrac45\le G_\beta(t)\le\tfrac23\int_0^{\pi/2}(\cos u)^{-\beta}du\le\tfrac23\cdot\frac{\pi/2}{1-\beta}=\frac{\pi}{3(1-\beta)} .
\end{equation}
Now $$\|\sigma_f\|_{L^2}^2=\frac13\int_0^{\frac14}f^2t^{-\frac13}G_{\frac23}(t)\,dt,$$ and \eqref{e:L2} follows from \eqref{e:Gbeta} with $\beta=\frac23$. Similarly, \eqref{e:mean} follows from $\int\sigma_f=\frac13\int f\,t^{-\frac13}G_{\frac23}\,dt$.

For \eqref{e:I}, write $z^\perp/|z|^2=(-\sin\theta,\cos\theta)/r$. The function $\sigma_f$ is even in $y$, because $\psi_A(x,-y)=\psi_A(x,y)$ and $S$ is symmetric. Hence the first component of $\II(\sigma_f)$ vanishes, and
\[
|\II(\sigma_f)|=\int_S\frac{\sigma_f\cos\theta}{r},\qquad \text{where \,}\cos\theta\in\left[\tfrac{\sqrt3}{2},1\right]\ \text{on } S.
\] Finally, $1/r=t^{-\frac13}(\cos3\theta)^{\frac13}$, so
\[
\int_S\frac{\sigma_f}{r}=\frac13\int_0^{\frac14}f(t)\,t^{-\frac23}G_{\frac13}(t)\,dt ,
\]
and \eqref{e:Gbeta} with $\beta=\frac13$ gives $\frac4{15}J_1\le\int_S\sigma_f/r\le\frac\pi6J_1$.
\end{proof}

\begin{rem}
The role of the cubic is visible in the proof. The angular factors $G_{\frac23}$ and $G_{\frac13}$ are bounded above and below \emph{uniformly in $t$}, so both $\|\sigma_f\|^2$ and $\II(\sigma_f)$ reduce to one-dimensional integrals with the \emph{same} critical weight. For the profile $f(t)=t^{-\frac13}$ both integrands are equal to $t^{-1}$. Thus the Cauchy--Schwarz inequality between $J_1$ and $J_2$ is an equality, up to constants.
\end{rem}

Fix once and for henceforth $\chi\in C^\infty(\R)$ with $0\le\chi\le1$, $\chi=0$ on $(-\infty,1]$, $\chi=1$ on $[2,\infty)$ and $0\le\chi'\le2$. Now we apply the previous general estimates to a~concrete function~$f$,  which has suitable properties to construct the~required counterexample in the next section. 

\begin{lemma}\label{l:profile}
Let $0<t_0\le2^{-8}$, $L=\ln\frac1{t_0}$, and
\[
f(t)=\chi\left(\frac{t}{t_0}\right)\,\bigl(1-\chi(8t)\bigr)\,t^{-\frac13}\quad(t>0),\qquad f(t)=0\quad(t\le0).
\]
Then:
\begin{itemize}
\item[\rm(a)] $f\in C^\infty(\R)$, $\supp f\subset[t_0,\frac14]$, $0\le f(t)\le t^{-\frac13}$, $f(t)=t^{-\frac13}$ on $[2t_0,\frac18]$, and $|f'|\le3t_0^{-\frac43}$;
\item[\rm(b)] $\frac L2\le J_1\le L$ and $\frac L2\le J_2\le L$;
\item[\rm(c)] $\sigma_f\in C^\infty(\overline B_1)$, $\www_A\cdot\nabla\sigma_f\equiv0$, $\|\sigma_f\|_{L^\infty}\le t_0^{-\frac13}$ and $\|\nabla\sigma_f\|_{L^\infty}\le9t_0^{-\frac43}$.
\end{itemize}
\end{lemma}

\begin{proof}
(a) The support and pointwise properties are immediate. Smoothness holds because $f=0$ on $(-\infty,t_0]$. The derivative $f'$ is the sum of three terms. The first is $t_0^{-1}\chi'(t/t_0)(1-\chi(8t))t^{-\frac13}$; it is supported in $[t_0,2t_0]$ and bounded by $2t_0^{-\frac43}$. The second is $-8\chi(t/t_0)\chi'(8t)t^{-\frac13}$; it is supported in $[\frac18,\frac14]$ and bounded by $32$. The third is $-\frac13\chi(t/t_0)(1-\chi(8t))t^{-\frac43}$; it is bounded by $\frac13t_0^{-\frac43}$. The first two have disjoint supports, and $32\le2t_0^{-\frac43}$. Hence $|f'|\le\frac73t_0^{-\frac43}$.

(b) Both $f^2t^{-\frac13}$ and $f\,t^{-\frac23}$ are bounded by $t^{-1}\mathbf 1_{[t_0,\frac14]}$ and equal $t^{-1}$ on $[2t_0,\frac18]$. Hence $J_i\le\ln\frac1{4t_0}\le L$ and $J_i\ge\ln\frac1{16t_0}\ge\frac L2$ (here we used $L\ge\ln256$).

(c) Let $U=\{z\ne0:|\arg z|<\frac\pi6\}$, and let $F=f\circ\psi_A$ on $U$, $F=0$ on $\R^2\setminus U$. Then $\psi_A$ is continuous and vanishes on $\d U$. So every $z_0\in\d U$ has a neighbourhood $N$ on which $\psi_A<t_0$, and therefore $F=0$ on $N$. Hence $F\in C^\infty(\R^2)$ and $\sigma_f=F|_{B_1}$. On $U\cap B_1$ we have $\nabla\sigma_f=f'(\psi_A)\nabla\psi_A$, with $|\nabla\psi_A|=3r^2\le3$. This gives the gradient bound and $\www_A\cdot\nabla\sigma_f=f'(\psi_A)\nabla^\perp\psi_A\cdot\nabla\psi_A=0$. The $L^\infty$ bound follows from (a) and $\psi_A\ge t_0$ on $\supp\sigma_f$.
\end{proof}

\section{Proof of Theorem~\ref{t:main} and Corollary~\ref{c:main}}\label{s:proof}

Let $0<t_0\le2^{-8}$, $L=\ln\frac1{t_0}$, and let $f$ be as in Lemma~\ref{l:profile}. Recall that $C_*\le\frac12$. Put
\begin{equation}\label{e:choice}
a=C_*\sqrt{3/\pi},\qquad \omega_1=a\,L^{-\frac12}\sigma_f.
\end{equation}
Below, $C_0,C$ denote universal constants, and $\tau\in(0,2^{-8}]$ is a universal threshold fixed below in Step~4.

\smallskip
\noindent\textbf{Step 1: the boundary datum.} By Lemma~\ref{l:profile}(c), $\omega_1\in C^\infty(\overline B_1)$ and $\www_A\cdot\nabla\omega_1\equiv0$. By \eqref{e:L2} and Lemma~\ref{l:profile}(b),
\begin{equation}\label{e:om1L2}
\tfrac{2}{5\pi}\,C_*^2\le\|\omega_1\|_{L^2}^2\le C_*^2 ,
\end{equation}
and by \eqref{e:I},
\begin{equation}\label{e:om1I}
|\II(\omega_1)|\ge a\,\tfrac{\sqrt3}{15}\,L^{\frac12}.
\end{equation}
Moreover, since $a<1$ and $L\ge1$, Lemma~\ref{l:profile}(c) gives
\[
\|\omega_1\|_{L^4}\le\pi^{\frac14}t_0^{-\frac13}\quad\text{and}\quad\|\nabla\omega_1\|_{L^2}\le9\sqrt\pi\,t_0^{-\frac43},
\qquad\text{so}\qquad
M=\|\omega_1\|_{L^4}+\|\nabla\omega_1\|_{L^2}\le18\,t_0^{-\frac43}.
\]

\smallskip
\noindent\textbf{Step 2: the solution and the frozen part.} By \eqref{e:om1L2}, we can apply Theorem~\ref{t:exist} with $\psi_A=\re z^3$ and $$\alpha=t_0^{-32}.$$ Let $\omega=\omega_1+\ooo$ be the solution, and let $\we=\alpha\www_A+\we_B$. By Lemmas~\ref{l:weakeq} and~\ref{l:NS}, $\we$ is a solution of \eqref{NS} in $B_1$ with the regularity stated in Theorem~\ref{t:main}. By Lemma~\ref{l:weighted}, \eqref{e:wAcubic} and $M^2(1+M)\le2M^3\le Ct_0^{-4}$,
\[
9\int_{B_1}r^4\ooo^{\,2}=\int_{B_1}|\www_A|^2\ooo^{\,2}\le C\,\alpha\,t_0^{-4}=C\,t_0^{32}\,t_0^{-4}, \qquad \text{that means, \,}  \ \|r^2\ooo\|_{L^2}\le C\,t_0^{14},
\]
and $\|\ooo\|_{L^4}\le CM\le Ct_0^{-\frac43}$. 

\smallskip
\noindent\textbf{Step 3: the error terms.} Take a positive small parameter $\delta<1$; its exact value will be specified later. 
We split $B_1=B_\delta\cup(B_1\setminus B_\delta)$. By Hölder's inequality, and since $\|r^{-1}\|_{L^{\frac43}(B_\delta)}=(3\pi)^{\frac34}\delta^{\frac12}$ and $\|r^{-3}\|_{L^2(B_1\setminus B_\delta)}\le(\pi/2)^{\frac12}\delta^{-2}$, we have 
\begin{align*}
\|\ooo\|_{L^2(B_1)}&\le\pi^{\frac14}\delta^{\frac12}\|\ooo\|_{L^4}+\delta^{-2}\|r^2\ooo\|_{L^2},\\
|\II(\ooo)|&\le\int_{B_\delta}\frac{|\ooo|}{r}+\int_{B_1\setminus B_\delta}\frac{|r^2\ooo|}{r^3}\le(3\pi)^{\frac34}\delta^{\frac12}\|\ooo\|_{L^4}+(\pi/2)^{\frac12}\delta^{-2}\|r^2\ooo\|_{L^2}.
\end{align*}
Now fix  $$\delta=t_0^6, $$ then Step~2 gives
\begin{equation}\label{e:errors}
\|\ooo\|_{L^2(B_1)}+|\II(\ooo)|\le C_0\bigl(t_0^{3-\frac43}+t_0^{-12+14}\bigr)\le 2C_0\,t_0^{\frac53}.
\end{equation}

\smallskip
\noindent\textbf{Step 4: vorticity energy, Dirichlet integral and mean increment.} Fix the universal threshold $\tau\in(0,2^{-8}]$ so small that for $t_0\le\tau$ the following  three conditions hold: 
\begin{eqnarray*}
2C_0t_0^{\frac53}\le\frac12\sqrt{2/(5\pi)}\,C_*,\\
2C_0t_0^{\frac53}\le a\sqrt3/30,\\
\ln(2+490\pi^2C_*^{-2}t_0^{-64})\le65L.
\end{eqnarray*}
Let $t_0\le\tau$. By \eqref{e:om1L2} and \eqref{e:errors},
\begin{equation}\label{e:Domega}
\frac{C_*^2}{10\pi}\le D_\omega=\|\omega\|^2_{L^2(B_1)}\le(2C_*)^2\le1 .
\end{equation}
By Lemma~\ref{l:cauchy}(c) and \eqref{e:wAcubic}, $\bigl|\sqrt D-6\sqrt\pi\,\alpha\bigr|\le\|\nabla\we_B\|_{L^2(B_1)}\le\|\omega\|_{L^2}\le1$. Hence $5\sqrt\pi\,\alpha\le\sqrt D\le7\sqrt\pi\,\alpha$, and
\begin{equation}\label{e:ratio}
25\pi\,t_0^{-64}\le\frac{D}{D_\omega}\le490\pi^2C_*^{-2}\,t_0^{-64},\qquad \ln\Bigl(2+\frac D{D_\omega}\Bigr)\le65L .
\end{equation}
By Lemma~\ref{l:NS}(iv), \eqref{e:om1I} and \eqref{e:errors},
\[
|\bw(1)-\we(0)|=\frac{1}{2\pi}|\II(\omega)|\ge\frac{1}{2\pi}\bigl(|\II(\omega_1)|-|\II(\ooo)|\bigr)\ge\frac{a\sqrt3}{60\pi}\,L^{\frac12}.
\]
On the other hand, by \eqref{e:Domega} and \eqref{e:ratio}, $\sqrt{\ln(2+D/D_\omega)D_\omega}\le2C_*\sqrt{65}\,L^{\frac12}$. Since $a/C_*=\sqrt{3/\pi}$, we obtain
\begin{equation}\label{e:final}
|\bw(1)-\we(0)|\ge c_1\sqrt{\ln\Bigl(2+\frac D{D_\omega}\Bigr)D_\omega},\qquad c_1=\frac{3}{120\,\pi^{3/2}\sqrt{65}} .
\end{equation}

\smallskip
\noindent\textbf{Step 5: conclusion.} Take $t_0=t_k=\tau2^{-k}$, $k\ge1$, and let $\we_k$ be the corresponding solutions. Then \eqref{e:Domega}--\eqref{e:final} give \eqref{e:main1} and \eqref{e:main2} with $c=\min\{c_1,C_*^2/(10\pi)\}$. In particular $$D_k/D_{\omega,k}\ge25\pi t_k^{-64}\to\infty.$$ 
This proves Theorem~\ref{t:main}.\qed

\begin{proof}[Proof of Corollary~\ref{c:main}]
Suppose the estimate holds with some $C$. Applying it to $\we_k$ and using \eqref{e:main2}, we get $c^2\ln(2+s_k)\le C^2\Lambda(2+s_k)$ with $s_k=D_k/D_{\omega,k}\to\infty$. This contradicts $\Lambda(s)/\ln s\to0$.

For the variance, $\widetilde D_{\omega,k}\le D_{\omega,k}$. Moreover $\widetilde D_{\omega,k}>0$: otherwise $\omega_k$ would be constant, and $\II(\omega_k)=0$ because $\int_{B_1}z^\perp|z|^{-2}=0$. This contradicts $|\II(\omega_k)|>0$. The function $t\mapsto t\ln(2+D/t)$ is increasing on $(0,\infty)$, since its derivative is $\ln(2+s)-\frac{s}{2+s}>0$ with $s=D/t$ (see also \cite[Lemma~13]{KZ26}). Hence \eqref{e:main2} implies
\[
|\bw_k(1)-\we_k(0)|^2\ge c^2\,\widetilde D_{\omega,k}\ln\left(2+\frac{D_k}{\widetilde D_{\omega,k}}\right),\qquad \tilde s_k:=\frac{D_k}{\widetilde D_{\omega,k}}\ge s_k\to\infty .
\]
The same argument as above, with $\tilde s_k$ in place of $s_k$, gives the contradiction.
\end{proof}

\begin{rem}[on the parameters]\label{r:param}
Any choice $\alpha=t_0^{-N}$ with a fixed $N\ge32$ works. Indeed, $\|r^2\ooo\|_{L^2}\le Ct_0^{N/2-2}$, so with $\delta=t_0^6$ the error \eqref{e:errors} is still $O(t_0^{\frac53})$, while $\ln(D/D_\omega)\le(2N+1)L$; only the constant $c$ depends on $N$. This is the precise meaning of ``the logarithm is forgiving''. The vorticity lives on the scales $t_0^{\frac13}\lesssim r\le1$. The fact that the strain must be polynomially large in $1/t_0$ in order to freeze it costs only a factor $O(1)$ in $\ln(D/D_\omega)$.
\end{rem}

\begin{rem}[the mean of the vorticity]\label{r:var}
In the construction $D_\omega$ and the variance $\widetilde D_\omega$ are in fact comparable. By \eqref{e:mean} and Lemma~\ref{l:profile}(a), $\bigl|\int\omega_1\bigr|\le aL^{-\frac12}\frac\pi3\int_0^{\frac14}t^{-\frac23}dt\le\pi L^{-\frac12}$. Also $|\int\ooo|\le\sqrt\pi\|\ooo\|_{L^2}\le Ct_0^{\frac53}$. So $\widetilde D_\omega=D_\omega-\frac1\pi(\int\omega)^2\ge\frac12D_\omega$ for $t_0$ small. Thus the counterexample is not an artifact of a large mean vorticity, which in any case does not affect \eqref{e:GWS}.
\end{rem}

\section{Remarks and open questions}\label{s:remarks}

\begin{rem}[why the saddle $xy$ gives only $\ln\ln$]\label{r:xy}
For $\psi_A=xy$, rotate by $\pi/4$ and use $\psi=\frac12r^2\cos2\theta$ on the sector $|\theta|<\pi/4$. The analogue of the change of variables in Lemma~\ref{l:coords} gives $dx\,dy=\frac12(\cos2\theta)^{-1}dt\,d\theta$, with $t=r^2\cos 2\theta$, up to the harmless factor $\frac12$ in $\psi$. The angular factor in $\|\sigma_f\|^2$ is now $\int_{|\theta|<\frac12\arccos t}(\cos2\theta)^{-1}d\theta\approx\frac12\ln\frac1t$, which is unbounded. The angular factor in $\II(\sigma_f)$ is $\int(\cos2\theta)^{-\frac12}d\theta$, which stays bounded. Hence, schematically, for $\|\sigma_f\|:=\|\sigma_f\|_{L^2(B_1)}$ we have
\[
\|\sigma_f\|^2\approx\int f(t)^2\ln\tfrac1t\,dt,\qquad |\II(\sigma_f)|\approx\int f(t)\,t^{-\frac12}\,dt .
\]
By the Cauchy--Schwarz inequality, for $f\ge0$ supported in $[t_0,\frac14]$,
\[
|\II(\sigma_f)|^2\lesssim\|\sigma_f\|^2\int_{t_0}^{\frac14}\frac{dt}{t\ln(1/t)}\approx\|\sigma_f\|^2\ln\ln\tfrac1{t_0} .
\]
Within the class of profiles $\sigma_f=f(xy)$, the ratio $|\II(\sigma_f)|/\|\sigma_f\|$ is therefore at most of order $(\ln\ln\frac1{t_0})^{\frac12}$. This is consistent with the growth obtained in \cite[Theorem~8]{KZ26}. The~two-sided comparisons ``$\approx$'' follow from the same computation as in the proof of Lemma~\ref{l:coords}, but the constants have not been written out here. The general principle is that for $\psi_A=\re z^n$ the angular weight is $(\cos n\theta)^{-2/n}$, which is integrable if and only if $n\ge3$ (Figure~\ref{fig:angular}). The case $n=2$ is exactly the borderline.
\end{rem}

\begin{rem}[higher harmonics]\label{r:higher}
For $\psi_A=\re z^n$ with $n\ge3$ and the profile $f(t)\approx t^{-1/n}$, one has $dx\,dy=\frac1n t^{2/n-1}(\cos n\theta)^{-2/n}dt\,d\theta$, and both $\|\sigma_f\|^2$ and $\II(\sigma_f)$ reduce to $\int t^{-1}dt$, exactly as in Lemma~\ref{l:coords}. So, it seems that the proof of Theorem~\ref{t:main} carries over, with $|\www_A|=nr^{n-1}$ and modified exponents in the choice of $\alpha$ and $\delta$. We have not written out the details, since nothing in the paper depends on this remark.
\end{rem}

\noindent\textbf{Open questions.}
\begin{itemize}
\item[(Q1)] \emph{Annuli.} Is the product $\ln(2+\mu)\ln(2+D/D_\omega)$ in \eqref{e:vortann} sharp? The factor $\ln(2+\mu)$ alone is attained, by the obstacle-problem example quoted after Theorem~\ref{t:first}. Our construction lives in a disk, and we do not know whether the two logarithms can be saturated simultaneously.
\item[(Q2)] \emph{The asymptotic regime.} Is there a vorticity version of the second basic estimate \eqref{e:second}, with $D_*$ partly replaced by the vorticity energy? This would be in the spirit of Theorem~\ref{t:vort}.
\end{itemize}
These questions are open as far as we know. We make no claim about their answers.

\

\noindent\textbf{AI Disclosure}: The authors used the AI tools (Perplexity and GPT 6.3-Astra) to assist with language polishing and checking proofs. The authors take full responsibility for the accuracy, originality, and integrity of the entire paper.

\section*{Acknowledgements}
The authors are deeply grateful to Dr. Xiao Ren for the valuable discussions.

\end{document}